\documentclass[11pt]{amsart}
\usepackage{amsmath,amssymb,amsthm,mathtools}
\usepackage[margin=1.1in]{geometry}
\usepackage{enumitem}
\usepackage[hidelinks]{hyperref}

\newtheorem{theorem}{Theorem}
\newtheorem{lemma}[theorem]{Lemma}
\newtheorem{proposition}[theorem]{Proposition}
\newtheorem{corollary}[theorem]{Corollary}
\theoremstyle{definition}

\newtheorem{example}[theorem]{Example}
\newtheorem{remark}[theorem]{Remark}

\newcommand{\Aut}{\operatorname{Aut}}
\newcommand{\Inn}{\operatorname{Inn}}
\newcommand{\Out}{\operatorname{Out}}
\newcommand{\Ad}{\operatorname{Ad}}
\newcommand{\KK}{\mathrm{KK}}
\newcommand{\OO}{\mathcal{O}}
\newcommand{\F}{\mathcal{F}}
\newcommand{\U}{\mathcal{U}}
\newcommand{\K}{\mathcal{K}}
\newcommand{\id}{\mathrm{id}}

\title{Simplicity of $\Out(\OO_n)$}
\author{Roberto Conti}
\address{Dipartimento di Scienze di Base e Applicate per l'Ingegneria,
Sapienza Universit\`a di Roma, Via A. Scarpa 16, I-00161 Roma, Italy.}
\email{roberto.conti@sbai.uniroma1.it}

\begin{document}
\begin{abstract}
We show that the outer automorphism group of a unital Kirchberg algebra
is simple as an abstract group whenever every automorphism has the
$\KK$-class of the identity. In particular $\Out(\OO_n)$ is simple for
$n\in\{2,3,\dots,\infty\}$, which answers a question of Aiello, Conti and
Rossi. The group is moreover uniformly simple: for $g\neq1$, every element
is a product of two conjugates of $g$ and two conjugates of $g^{-1}$. The new
ingredient is a Baire category argument producing, for every outer
automorphism $\alpha$, a generic $\beta$ for which the commutator
$[\alpha,\beta]$ is aperiodic.
\end{abstract}

\maketitle

\section{Introduction}

The automorphism groups of the Cuntz algebras $\OO_n$ and several of their
notable subgroups have been studied from various points of view; see
e.g.\ \cite{CHS,ACR,BCN} and the references therein. In particular, it was
shown in \cite[Propositions 4.3, 4.6]{CHS} that the classes of aperiodic automorphisms lie in the
commutator subgroup of $\Out(\OO_n)$, and that $\Out(\OO_2)$ and its
commutator subgroup are generated by elements of finite order. Whether
$\Out(\OO_2)$ is simple was asked in \cite[Question~4.28(1)]{ACR}.

Throughout, for a unital $C^*$-algebra $A$ we write
$q\colon\Aut(A)\to\Out(A)=\Aut(A)/\Inn(A)$ for the quotient map. An
automorphism $\alpha$ is \emph{aperiodic} if $\alpha^m$ is outer for every
$m\ge1$, equivalently if $q(\alpha)$ has infinite order. A
\emph{Kirchberg algebra} is a separable, nuclear, purely infinite, simple
$C^*$-algebra.

\begin{theorem}\label{thm:main}
Let $A$ be a unital Kirchberg algebra such that every automorphism of $A$
has the $\KK$-class of $\id_A$. Then $\Out(A)$ is simple. More precisely,
for every $g\in\Out(A)\setminus\{1\}$, every element of $\Out(A)$ is a
product of two conjugates of $g$ and two conjugates of $g^{-1}$.
\end{theorem}

\begin{corollary}\label{cor:On}
For $n=2,3,\dots$ and $n=\infty$, the group $\Out(\OO_n)$ is simple, with
the uniform bound of Theorem~\ref{thm:main}.
\end{corollary}

The proof of Theorem~\ref{thm:main} combines one new lemma
(Lemma~\ref{lem:commutator}) with three consequences of the classification
theory of Kirchberg algebras (Propositions~\ref{prop:dense},
\ref{prop:conj} and~\ref{prop:generic}). Section~\ref{sec:lemma} contains
the lemma, Section~\ref{sec:inputs} the three propositions, and
Section~\ref{sec:proofs} the proofs of the theorem and the corollary.

\subsection*{Topology and central sequences}
We equip $\Aut(A)$ with the point-norm topology. When $A$ is separable this
makes $\Aut(A)$ a Polish group, so the Baire category theorem applies: a
countable intersection of dense open sets is dense, and two comeagre sets
intersect. Composition and inversion are continuous; in particular, for
fixed $\alpha\in\Aut(A)$, $m\ge1$ and $y\in A$, the map
$\beta\mapsto[\alpha,\beta]^m(y)$ is continuous, where
$[\alpha,\beta]=\alpha\beta\alpha^{-1}\beta^{-1}$.

Fix a free ultrafilter $\omega$ on $\mathbb N$ and let
$A_\omega=\ell^\infty(\mathbb N,A)/c_\omega(\mathbb N,A)$ be the norm
ultrapower, with $A\subseteq A_\omega$ as constant sequences. Put
$\F=A_\omega\cap A'$. Kirchberg's central sequence algebra is
$F_\omega(A)=(A_\omega\cap A')/\mathrm{Ann}(A,A_\omega)$, where
$\mathrm{Ann}(A,A_\omega)=\{x\in A_\omega: xA=Ax=0\}$; since $A$ is unital
this annihilator is zero (take $a=1$), so $F_\omega(A)=\F$. Every
$\gamma\in\Aut(A)$ acts coordinatewise on $A_\omega$, leaving $\F$
invariant; we write $\gamma_\omega$ for the induced automorphism of $\F$.
If $w\in\U(A)$ then $\Ad(w)_\omega=\id_\F$, because elements of $\F$
commute with $w$.

We use the following results of Kirchberg and Szab\'o.

\begin{enumerate}[label=(S\arabic*)]
\item\label{S1} If $A$ is a Kirchberg algebra, then $F_\omega(A)$ is simple
\cite[Proposition~3.2]{Sz}; in particular its centre is $\mathbb C1$.
\item\label{S2} If $A$ is separable and simple and $\alpha\in\Aut(A)$ is
outer, then $\alpha_\omega$ is outer on $F_\omega(A)$
\cite[Theorem~3.1]{Sz}; in particular $\alpha_\omega\neq\id_\F$.
\end{enumerate}

\section{Aperiodic commutators}\label{sec:lemma}

\begin{lemma}\label{lem:commutator}
Let $A$ be a unital Kirchberg algebra in which $\Inn(A)$ is point-norm
dense in $\Aut(A)$, and let $\alpha\in\Aut(A)$ be outer. Then the set of
$\beta\in\Aut(A)$ such that $[\alpha,\beta]$ is aperiodic is a dense
$G_\delta$; in particular it is nonempty.
\end{lemma}

\begin{proof}
Let $\theta=\alpha_\omega$, an automorphism of $\F$ different from the
identity by~\ref{S2}.

\emph{Step 1: choice of $h$ and $x$.} Since $\F$ is spanned by its
self-adjoint part, there is $h=h^*\in\F$ with $\theta(h)\neq h$. Let
$d=\theta(h)-h$. Then $d$ is not a scalar: if $d=\lambda1$, then
$\lambda\in\mathbb R\setminus\{0\}$ and
$\operatorname{sp}(\theta(h))=\operatorname{sp}(h)+\lambda$, whereas
$\operatorname{sp}(\theta(h))=\operatorname{sp}(h)$, and a nonempty compact
subset of $\mathbb R$ is not invariant under a nonzero translation. By~\ref{S1}
$d$ is not central, so there is a contraction $x\in\F$ with $[d,x]\neq0$. The
elements $h$, $d$, $x$ are fixed from now on.

\emph{Step 2: the constants $\varepsilon_m$.} Fix $m\ge1$. For
$t\in\mathbb R$ let $u_t=e^{ith}\in\U(\F)$ and
$c_t=\theta(u_t)u_t^*=e^{it\theta(h)}e^{-ith}\in\U(\F)$. Expanding the
exponentials as norm-convergent power series,
\[
c_t=1+itd+O(t^2),\qquad c_t^m=1+imtd+O(t^2),\qquad
[c_t^m,x]=imt[d,x]+O(t^2)\quad(t\to0).
\]
Hence $[c_t^m,x]\neq0$ for small $t\neq0$. Fix such a $t=t(m)$ and write
$u=u_{t(m)}$, $c=c_{t(m)}$; note that $u$ and $c$ depend on $m$, while $x$
does not. Set
\[
\varepsilon_m=\tfrac12\|\Ad(c^m)(x)-x\|=\tfrac12\|[c^m,x]\|>0.
\]

\emph{Step 3: commutators with explicit inner automorphisms.} Choose a
bounded self-adjoint sequence $(h_i)$ representing $h$, put
$u_i=e^{it(m)h_i}\in\U(A)$, so that $(u_i)$ represents $u$, and choose
contractions $x_i\in A$ representing $x$ (rescale any lift by
$\max(1,\|x_i\|)^{-1}$). As $u,x\in\F$,
\begin{equation}\label{eq:central}
\lim_{i\to\omega}\|[u_i,a]\|=\lim_{i\to\omega}\|[x_i,a]\|=0\qquad(a\in A).
\end{equation}
Fix an arbitrary $v\in\U(A)$ and let $\beta_i=\Ad(vu_i)$. Then:
\begin{enumerate}[label=(\alph*)]
\item $\beta_i\to\Ad(v)$ along $\omega$ in the point-norm topology, since
$\|\beta_i(a)-\Ad(v)(a)\|=\|[u_i,a]\|$.
\item Using $\alpha\Ad(w)\alpha^{-1}=\Ad(\alpha(w))$,
\[
[\alpha,\beta_i]=\Ad(\alpha(vu_i))\Ad(u_i^*v^*)=\Ad(w_i),\qquad
w_i=\alpha(v)\alpha(u_i)u_i^*v^*.
\]
\item $(\alpha(u_i))$ represents $\theta(u)$, so $(w_i)$ represents
$\alpha(v)\,c\,v^*=bc$ with $b=\alpha(v)v^*\in\U(A)$, because $c\in\F$
commutes with $v^*$.
\item Since $b\in A$ commutes with $c\in\F$, we have $(bc)^m=b^mc^m$; and since
$\Ad(c^m)(x)\in\F$ commutes with $b^m$,
\begin{equation}\label{eq:displacement}
\lim_{i\to\omega}\|[\alpha,\beta_i]^m(x_i)-x_i\|
=\|\Ad(b^mc^m)(x)-x\|=\|\Ad(c^m)(x)-x\|=2\varepsilon_m .
\end{equation}
\end{enumerate}
The right-hand side of \eqref{eq:displacement} does not depend on $v$.

\emph{Step 4: dense open sets.} Let $(a_j)_{j\ge1}$ be dense in the unit
ball of $A$. For $m,k\ge1$ let $U_{m,k}$ be the set of $\beta\in\Aut(A)$
for which some contraction $y\in A$ satisfies
\begin{equation}\label{eq:Umk}
\|[y,a_j]\|<1/k\quad(1\le j\le k),\qquad
\|[\alpha,\beta]^m(y)-y\|>\varepsilon_m .
\end{equation}
For fixed $y$ the first condition does not involve $\beta$ and the second
defines an open set of $\beta$'s; hence $U_{m,k}$, a union of open sets, is
open. To see that $U_{m,k}$ is dense, let $W\subseteq\Aut(A)$ be open and
nonempty. By density of $\Inn(A)$, $W$ contains some $\Ad(v)$; use this $v$
in Step~3. By (a), \eqref{eq:central} and \eqref{eq:displacement}, each of
the sets
\[
\{i:\beta_i\in W\},\quad
\{i:\|[x_i,a_j]\|<1/k,\ 1\le j\le k\},\quad
\{i:\|[\alpha,\beta_i]^m(x_i)-x_i\|>\varepsilon_m\}
\]
belongs to $\omega$, hence so does their intersection. For any $i$ in it,
$y=x_i$ witnesses \eqref{eq:Umk}, so $\beta_i\in W\cap U_{m,k}$.

\emph{Step 5: conclusion.} By the Baire category theorem,
$R=\bigcap_{m,k}U_{m,k}$ is a dense $G_\delta$. Let $\beta\in R$ and
$m\ge1$, and for each $k$ let $y_k$ witness $\beta\in U_{m,k}$. The sequence
$(y_k)$ is central: if $\|a\|\le1$ and $\|a-a_j\|<\delta$, then for $k\ge j$
we get $\|[y_k,a]\|<1/k+2\delta$. If $[\alpha,\beta]^m=\Ad(w)$ for some
$w\in\U(A)$, then
\[
\|[\alpha,\beta]^m(y_k)-y_k\|=\|[w,y_k]\|\longrightarrow0,
\]
contradicting \eqref{eq:Umk}. Hence $[\alpha,\beta]^m$ is outer for every
$m\ge1$.
\end{proof}

\section{Three consequences of classification}\label{sec:inputs}

In this section $A$ is a unital Kirchberg algebra such that every
automorphism of $A$ has the $\KK$-class of $\id_A$. By Kirchberg's theorem,
$\OO_\infty\otimes A\cong A$ \cite{KP}, \cite[Theorem~2.1.5]{Ph}.

\begin{proposition}\label{prop:dense}
Every automorphism of $A$ is asymptotically inner. In particular $\Inn(A)$
is dense in $\Aut(A)$.
\end{proposition}

\begin{proof}
Let $\alpha\in\Aut(A)$ and let $e\in\K$ be a rank-one projection. By
Kirchberg's theorem \cite[Theorem~2.1.5]{Ph} we have
$A\cong\OO_\infty\otimes A$, so \cite[Lemma~4.1.2]{Ph} applies to the full
homomorphisms $\id_\K\otimes\alpha$ and $\id_{\K\otimes A}$ from
$\K\otimes A$ to itself, which have the same $\KK$-class. It gives a
continuous path $t\mapsto U_t$ of unitaries in $(\K\otimes A)^+$ with
$U_t(e\otimes\alpha(a))U_t^*\to e\otimes a$ for all $a\in A$. Now argue as
in the proof of \cite[Theorem~4.1.4(1)]{Ph}. Since
$U_t(e\otimes1)U_t^*\to e\otimes1$, there is a continuous unitary path
$V_t\to1$ with $V_tU_t(e\otimes1)U_t^*V_t^*=e\otimes1$; replacing $U_t$ by
$V_tU_t$, we may assume that $U_t$ commutes with $e\otimes1$.

Since $e$ has rank one, $e\K e=\mathbb Ce$, hence
$(e\otimes1)(\K\otimes A)^+(e\otimes1)=e\otimes A$, and $a\mapsto e\otimes a$
is a unital isomorphism of $A$ onto this corner (whose unit is $e\otimes1$).
As $U_t$ commutes with $e\otimes1$, the element $(e\otimes1)U_t(e\otimes1)$
is a unitary of the corner, hence equal to $e\otimes w_t$ for a unique
$w_t\in\U(A)$, depending continuously on $t$. Using the commutation again,
\[
(e\otimes1)\,U_t(e\otimes\alpha(a))U_t^*\,(e\otimes1)
=(e\otimes w_t)(e\otimes\alpha(a))(e\otimes w_t^*)
=e\otimes w_t\alpha(a)w_t^*,
\]
and the left-hand side tends to $e\otimes a$. Hence
$\Ad(w_t)\circ\alpha\to\id_A$ in the point-norm topology, and taking
inverses, $\Ad(w_t^*)\to\alpha$.
\end{proof}

\begin{remark}\label{rem:dense-On}
For the Cuntz algebras, Proposition~\ref{prop:dense} can also be quoted
directly. For $2\le n<\infty$, two unital homomorphisms
$\OO_n\to\OO_n$ with the same $\KK$-class are approximately unitarily
equivalent: this is R\o rdam's theorem \cite[Theorem~3.6]{Ro} for $n$ even
and \cite[Theorem~4.2]{Ph44} for $n$ odd, as summarised in
\cite[Theorem~2.1.3]{Ph}. For $n=\infty$, any two unital endomorphisms of
$\OO_\infty$ are asymptotically unitarily equivalent
\cite[Proposition~2.2.7]{Ph}, with no $\KK$-theoretic input at all.
\end{remark}

\begin{proposition}\label{prop:conj}
The elements of infinite order in $\Out(A)$ form a single conjugacy class.
\end{proposition}

\begin{proof}
Let $q(\gamma)$, $q(\gamma')$ have infinite order, i.e.\ $\gamma,\gamma'$
are aperiodic. They have the same $\KK$-class, namely that of $\id_A$, so
by Nakamura's theorem \cite[Theorem~9]{Na} 
they are outer conjugate: there are $\mu\in\Aut(A)$ and $u\in\U(A)$ with
$\mu\gamma\mu^{-1}=\Ad(u)\circ\gamma'$. Applying $q$ gives
$q(\gamma')=q(\mu)q(\gamma)q(\mu)^{-1}$.
\end{proof}

\begin{proposition}\label{prop:generic}
Every element of $\Out(A)$ is a product of two elements of infinite order.
\end{proposition}

\begin{proof}
Since $\OO_\infty\otimes A\cong A$, by \cite[Corollary~5.14]{PhR} the automorphisms with the Rokhlin
property in the sense of \cite[Definition~5.5]{PhR} contain a dense $G_\delta$ subset $P$ of $\Aut(A)$.

\emph{Every $\gamma\in P$ is aperiodic.} Fix $m\ge1$. Applying \cite[Definition~5.5]{PhR} with $n=m+1$
 gives towers of heights $m+1$ and $m+2$, along an increasing
sequence of finite subsets of $A$ with tolerances tending to zero, gives in
$\F$ mutually orthogonal projections
$e^{(0)}_0,\dots,e^{(0)}_{m},e^{(1)}_0,\dots,e^{(1)}_{m+1}$ with sum $1$
and $\gamma_\omega(e^{(\ell)}_j)=e^{(\ell)}_{j+1}$ for $j<m$ if $\ell=0$
and for $j<m+1$ if $\ell=1$. Some $e^{(\ell)}_j$ is nonzero, and
$e^{(\ell)}_j=\gamma_\omega^{\,j}(e^{(\ell)}_0)$, so
$e:=e^{(\ell)}_0\neq0$. Since $m$ is smaller than the height of the tower,
$\gamma_\omega^m(e)=e^{(\ell)}_m\perp e$, hence $\gamma_\omega^m\neq\id_\F$.
As inner automorphisms act trivially on $\F$, $\gamma^m$ is outer.

\emph{Factorisation.} Let $\gamma\in\Aut(A)$. Inversion and left
translation by $\gamma$ are homeomorphisms, so $\gamma P^{-1}$ is
comeagre and $P\cap\gamma P^{-1}\neq\emptyset$. If $\delta=\gamma\rho^{-1}$
lies in this intersection with $\rho\in P$, then $\gamma=\delta\rho$ with
$\delta,\rho\in P$. Applying $q$ proves the claim.
\end{proof}

\section{Proofs of Theorem~\ref{thm:main} and Corollary~\ref{cor:On}}
\label{sec:proofs}

\begin{proof}[Proof of Theorem~\ref{thm:main}]
Let $g=q(\alpha)\neq1$. By Proposition~\ref{prop:dense},
Lemma~\ref{lem:commutator} applies and gives $\beta$ such that
$[\alpha,\beta]$ is aperiodic. Put $b=q(\beta)$. Then
\[
[g,b]=g\cdot\big(bg^{-1}b^{-1}\big)
\]
has infinite order and is a product of a conjugate of $g$ and a conjugate
of $g^{-1}$. By Proposition~\ref{prop:conj}, every element of infinite
order is conjugate to $[g,b]$, hence is also such a product. By
Proposition~\ref{prop:generic}, every element of $\Out(A)$ is a product of
two elements of infinite order, hence a product of two conjugates of $g$
and two conjugates of $g^{-1}$. In particular, any normal subgroup
containing $g$ is all of $\Out(A)$.
\end{proof}

\begin{proof}[Proof of Corollary~\ref{cor:On}]
The Cuntz algebras $\OO_n$ are unital Kirchberg algebras in the UCT class
\cite{RS,Ka}, with \cite{Cu}
\[
\big(K_0(\OO_n),[1],K_1(\OO_n)\big)=
\begin{cases}
(\mathbb Z/(n-1)\mathbb Z,\ 1,\ 0), & 2\le n<\infty,\\
(\mathbb Z,\ 1,\ 0), & n=\infty.
\end{cases}
\]
Since $[1]$ generates $K_0(\OO_n)$ and automorphisms are unital, every
automorphism acts as the identity on $K_*(\OO_n)$. As $K_1(\OO_n)=0$, both
$\mathrm{Ext}^1$ terms in the universal coefficient sequence for
$\KK(\OO_n,\OO_n)$ vanish, so
$\KK(\OO_n,\OO_n)\cong\mathrm{Hom}(K_0(\OO_n),K_0(\OO_n))$ \cite{RS}, and
every automorphism has the $\KK$-class of the identity.
Theorem~\ref{thm:main} applies.
\end{proof}

\begin{example}
The hypothesis of Theorem~\ref{thm:main} holds beyond the Cuntz algebras.
For instance, let $k\ge1$ be odd and let $A$ be the unital UCT Kirchberg
algebra with $(K_0(A),[1],K_1(A))=(\mathbb Z/k\mathbb Z,1,\mathbb Z/2\mathbb Z)$,
which exists by the range of the invariant. Every automorphism fixes
$[1]$, hence acts trivially on $K_0$, and acts trivially on $K_1$ since
$\Aut(\mathbb Z/2\mathbb Z)$ is trivial. As $\gcd(k,2)=1$, both
$\mathrm{Ext}^1(\mathbb Z/k,\mathbb Z/2)$ and
$\mathrm{Ext}^1(\mathbb Z/2,\mathbb Z/k)$ vanish, so every automorphism is
$\KK$-trivial and $\Out(A)$ is simple.
\end{example}

\begin{remark}
For a general unital Kirchberg algebra one may ask whether the subgroup of
$\Out(A)$ consisting of classes of approximately inner automorphisms is
simple. Lemma~\ref{lem:commutator} works verbatim inside the closed
subgroup $\overline{\Inn}(A)$. The difficulty lies in the inputs: approximate
innerness is governed by $\mathrm{KL}$ rather than $\KK$, whereas
Nakamura's theorem is formulated in terms of $\KK$-classes, and the
genericity of Rokhlin automorphisms would be needed inside
$\overline{\Inn}(A)$. When $K_*(A)$ is finitely generated and $A$ satisfies
the UCT, $\mathrm{KL}=\KK$, and this seems a natural setting in which
the question should have an affirmative answer.
\end{remark}

\subsection*{AI declaration}
OpenAI's GPT-6 Astra was used in developing and checking the arguments and
in preparing the manuscript. Anthropic's Claude Opus 5.5 was also helpful
in organizing the exposition. The author has reviewed the entire manuscript
and takes full responsibility for all arguments and statements in the final
text.

\end{document}